\documentclass[11pt,letterpaper]{amsart}

\usepackage{graphicx}
\usepackage{amssymb}
\usepackage{amsthm}
\usepackage{amsmath}
\usepackage{stmaryrd}
\usepackage{cite}
\usepackage[mathscr]{eucal}
\usepackage{hyperref}
\usepackage[margin=1.7in]{geometry}
\usepackage{comment}
\usepackage{caption}
\usepackage{subcaption}
\usepackage[permil]{overpic}
\usepackage{url}
\usepackage{placeins}

\title{An improved Bochner technique for K\"ahler manifolds}

\author[Xiaolong Li]{Xiaolong Li}
\address{Department of Mathematics and Statistics, Auburn University, Auburn, AL, 36849, USA}
\email{xil0005@auburn.edu}

\author[Fabio Ricci]{Fabio Ricci}
\address{Department of Mathematics, 
University of California, Santa Cruz, 
1156 High Street, 
Santa Cruz, CA 95064, 
USA}
\email{fabio@ucsc.edu}

\author[Matthias Wink]{Matthias Wink}
\address{Department of Mathematics, University of California, Santa Barbara, South Hall 6607, Santa Barbara, CA 93106, USA}
\email{wink@math.ucsb.edu}

\makeatletter
\@namedef{subjclassname@2020}{
\textup{2020} Mathematics Subject Classification}
\makeatother



\begin{document}
\newcommand{\Ext}{\bigwedge\nolimits}
\newcommand{\Div}{\operatorname{div}}
\newcommand{\Hol} {\operatorname{Hol}}
\newcommand{\diam} {\operatorname{diam}}
\newcommand{\Scal} {\operatorname{Scal}}
\newcommand{\scal} {\operatorname{scal}}
\newcommand{\Ric} {\operatorname{Ric}}
\newcommand{\Hess} {\operatorname{Hess}}
\newcommand{\grad} {\operatorname{grad}}
\newcommand{\Sect} {\operatorname{Sect}}
\newcommand{\Rm} {\operatorname{Rm}}
\newcommand{ \Rmzero } {\mathring{\Rm}}
\newcommand{\Rc} {\operatorname{Rc}}
\newcommand{\Curv} {S_{B}^{2}\left( \mathfrak{so}(n) \right) }
\newcommand{ \tr } {\operatorname{tr}}
\newcommand{ \id } {\operatorname{id}}
\newcommand{ \Riczero } {\mathring{\Ric}}
\newcommand{ \ad } {\operatorname{ad}}
\newcommand{ \Ad } {\operatorname{Ad}}
\newcommand{ \dist } {\operatorname{dist}}
\newcommand{ \rank } {\operatorname{rank}}
\newcommand{\Vol}{\operatorname{Vol}}
\newcommand{\dVol}{\operatorname{dVol}}
\newcommand{ \zitieren }[1]{ \hspace{-3mm} \cite{#1}}
\newcommand{ \pr }{\operatorname{pr}}
\newcommand{\diag}{\operatorname{diag}}
\newcommand{\Lagr}{\mathcal{L}}
\newcommand{\av}{\operatorname{av}}
\newcommand{ \floor }[1]{ \lfloor #1 \rfloor }
\newcommand{ \ceil }[1]{ \lceil #1 \rceil }
\newcommand{\Sym} {\operatorname{Sym}}
\newcommand{\bcirc}{ \ \bar{\circ} \ }
\newcommand{\conj}[1]{ \overline{ #1 } }
\newcommand{\sign}[1]{\operatorname{sign}(#1)}
\newcommand{\cone}{\operatorname{cone}}
\newcommand{\pbd}{\varphi_{bar}^{\delta}}

\newtheorem{theorem}{Theorem}[section]
\newtheorem{definition}[theorem]{Definition}
\newtheorem{example}[theorem]{Example}
\newtheorem{remark}[theorem]{Remark}
\newtheorem{lemma}[theorem]{Lemma}
\newtheorem{proposition}[theorem]{Proposition}
\newtheorem{corollary}[theorem]{Corollary}
\newtheorem{assumption}[theorem]{Assumption}
\newtheorem{acknowledgment}[theorem]{Acknowledgment}
\newtheorem{DefAndLemma}[theorem]{Definition and lemma}

\newcommand{\R}{\mathbb{R}}
\newcommand{\N}{\mathbb{N}}
\newcommand{\Z}{\mathbb{Z}}
\newcommand{\Q}{\mathbb{Q}}
\newcommand{\C}{\mathbb{C}}
\newcommand{\F}{\mathbb{F}}
\newcommand{\X}{\mathcal{X}}
\newcommand{\D}{\mathcal{D}}
\newcommand{\Cont}{\mathcal{C}}

\renewcommand{\labelenumi}{(\alph{enumi})}
\newtheorem{maintheorem}{Theorem}[]
\renewcommand*{\themaintheorem}{\Alph{maintheorem}}
\newtheorem*{theorem*}{Theorem}
\newtheorem*{corollary*}{Corollary}
\newtheorem*{remark*}{Remark}
\newtheorem*{example*}{Example}
\newtheorem*{question*}{Question}
\newtheorem*{definition*}{Definition}
\newtheorem{conjecture}{Conjecture}
\renewcommand*{\theconjecture}{\Alph{conjecture}}
\newtheorem*{conjecture*}{Conjecture}

\begin{abstract}
    We prove vanishing and rigidity results for holomorphic forms and harmonic $(n-1,1)$-forms on closed K\"ahler manifolds. For example, for $n \geq 3$ we show that every harmonic $(n-1,1)$-form on a closed K\"ahler manifold with $(n-1)^2$-nonnegative K\"ahler curvature operator is parallel. The main new tools are improved Bochner formulas.
\end{abstract}

\maketitle

\section{Introduction}

For a closed K\"ahler manifold $(M,g)$, it is an interesting question how the curvature restricts the Dolbeault cohomology of the underlying complex manifold. In particular, we are interested in bounds on the Hodge numbers $h^{p,q}(M).$  One of the earliest results, going back to Bochner's work \cite{BochnerVectorFieldsAndRic}, is that $h^{p,0}(M)=0$ provided the Ricci curvature is $p$-positive. Here, a self-adjoint operator is $k$-positive if the sum of its lowest $k$ eigenvalues is positive. Following Yang's \cite{YangRCPositivity} resolution of Yau's conjecture that closed K\"ahler manifolds with positive holomorphic sectional curvature are projective and rationally connected, various more refined curvature conditions, which imply vanishing of holomorphic forms, have been introduced, for example by Ni \cite{NiFundamentalGroupRationalConnectedness} or Ni-Zheng \cite{NiZhengComparisonAndVanishingKaehler, NiZhengPositivityAndKodaira}.

Characterizations of complex projective space, such as Mori \cite{MoriProjectiveManifoldsWithAmpleTangentBundles} and Siu-Yau's \cite{SiuYauCompactKaehlerPosBiholCurv} theorem that closed K\"ahler manifolds with positive bisectional curvature are biholomorphic to complex projective space, provide control on all Hodge numbers. While this was generalized to positive orthogonal bisectional curvature by Chen \cite{ChenPosOrthBisectCurv} and Gu-Zhang \cite{GuZhangExtensionMokTheorem}, results exhibiting curvature conditions that control individual Hodge numbers remain limited. 

Results of this type were obtained in \cite{PetersenWinkHodgeNumbers} by Petersen and the third author, who introduced new representation-theoretic ideas to the Bochner technique, building up on \cite{PetersenWinkNewCurvatureConditionsBochner}. The curvature conditions in \cite{PetersenWinkHodgeNumbers} are phrased in terms of the K\"ahler curvature operator. 

Recall that the Riemannian curvature operator vanishes on the orthogonal complement of the holonomy algebra. The K\"ahler curvature operator is the induced operator $\mathcal{R} \colon \Lambda^{1,1}_{\R}TM \to \Lambda^{1,1}_{\R}TM.$ Let $\lambda_1 \leq \ldots \leq \lambda_{n^2}$ denote its eigenvalues and set
\begin{align*}
     s_k(\mathcal{R})=\lambda_1 + \ldots + \lambda_{\lfloor k \rfloor} + \left( k - \lfloor k \rfloor \right) \lambda_{\lfloor k \rfloor+1}.
\end{align*}
The K\"ahler curvature operator $\mathcal{R}$ is called $k$-nonnegative if $s_k(\mathcal{R}) \geq 0$ and $k$-positive if $s_k(\mathcal{R})>0$.

In \cite{PetersenWinkHodgeNumbers}, Petersen and the third author proved that $h^{p,q}(M)= \delta_{pq}$ provided that the K\"ahler curvature operator is $\left( n+1-\frac{p^2+q^2}{p+q}\right)$-positive. In particular, for $n \geq 3$ this says that $h^{n-1,1}(M)=0$ provided $\mathcal{R}$ is $\left( 3- \frac{2}{n}\right)$-positive. In \cite{WinkVanishingN11}, it was shown that in fact $h^{n-1,1}(M)=0$ provided $\mathcal{R}$ is $\frac{n^2-n+2}{2}$-positive and $n \geq 4$. For comparison, $M$ has positive Ricci curvature if the K\"ahler curvature operator is $n$-positive. We note that \cite{PetersenWinkHodgeNumbers, WinkVanishingN11} also prove the corresponding rigidity results, i.e., that all harmonic $(p,q)$-forms are parallel provided the corresponding nonnegativity condition holds.

The following theorem improves upon these results.

\begin{maintheorem}
\label{MainTheoremN11Forms}
Let $n \geq 3$ and $(M,g)$ be a closed connected K\"ahler manifold of complex dimension $n.$ Set
\begin{align*}
    k = (n-1)^2+\frac{1}{(n-1)^2}.
\end{align*}

If the K\"ahler curvature operator $\mathcal{R}$ of $(M,g)$ is $k$-nonnegative, then every harmonic $(n-1,1)$-form is parallel and $h^{n-1,1}(M) \leq n^2$. 

If, in addition, $\mathcal{R}$ is $k$-positive
at one point, then $h^{n-1,1}(M)=0.$

On the other hand, if $h^{n-1,1}(M)>0$, then $\mathcal{R} \geq 0$ and $s_{(n-1)^2+1}(\mathcal{R}) \equiv 0.$
\end{maintheorem}

It is an interesting question to find the optimal $k$-nonnegativity condition so that all harmonic $(n-1,1)$-forms are parallel. A natural candidate would be $k=n^2-4$ as the K\"ahler curvature operator of  $T^{n-2}\times\mathbb{CP}^{2}$ has $(n^2-4)$-dimensional kernel yet $h^{n-1,1}=1.$ \vspace{2mm}

We note that vanishing and rigidity results for harmonic $(n-1,1)$-forms, or more generally harmonic $(p,q)$-forms, in terms of eigenvalue conditions on the Calabi curvature operator were obtained in \cite{ BNPSWCalabiCurvatureOperator, WangYangWeitzenbockBochnerKodaira}, extending the characterization of complex projective space in \cite{OgiueTachibanaKaehlerManifoldsPosCurvOp}. For a characterization of complex projective space in terms of the curvature operator of the second kind, see \cite{LiKaehlerCurvSecondKind}. 

For the second Betti number, a direct argument that $b_2(M)=1$ provided $M$ has positive (orthogonal) bisectional curvature was given in \cite{BishopGoldbergCohomKaehler, WilkingALieAlgebriaicApproach}. 

Mok's celebrated work \cite{MokUniformizationKaehler} establishes the rigidity results corresponding to Mori \cite{MoriProjectiveManifoldsWithAmpleTangentBundles} and Siu-Yau's \cite{SiuYauCompactKaehlerPosBiholCurv} seminal work. \vspace{2mm}

In order to prove Theorem \ref{MainTheoremN11Forms}, by the Lefschetz decomposition, we need to control primitive $(n-1,1)$-forms and holomorphic $(n-2)$-forms. For primitive $(n-1,1)$-forms, we generalize the approach in \cite{WinkVanishingN11}. The key new ingredients are the family of Bochner formulas in Lemma \ref{LemmaBochnerFormulas} and the description of their curvature terms in Corollary \ref{CurvatureTermFamilyBochner}. In contrast to \cite{WinkVanishingN11}, the curvature condition in Theorem \ref{MainTheoremN11Forms} does not control holomorphic $(n-2,0)$-forms directly via Bochner's result \cite{BochnerVectorFieldsAndRic}. We therefore establish the following result:

\begin{maintheorem}
\label{MainTheoremHolomForms}
Let $(M,g)$ be a closed connected K\"ahler manifold of complex dimension $n$, and let
$1\leq p \leq n$. 

If the K\"ahler curvature operator $\mathcal{R}$ is $p(2n-p)$-nonnegative, then every holomorphic $(p,0)$-form is parallel and $h^{p,0}(M) \leq \binom{n}{p}.$

If, in addition, $\mathcal{R}$ is $p(2n-p)$-positive at one point, then $h^{p,0}(M)=0$.
\end{maintheorem}

Theorem \ref{MainTheoremHolomForms} is geometrically optimal in the sense that $T^p \times \mathbb{CP}^{n-p}$ has nonnegative K\"ahler curvature operator with $p(2n-p)$-dimensional kernel, while $h^{p,0}=1.$ \vspace{2mm}

For $p=n,$ Theorem \ref{MainTheoremHolomForms} recovers Bochner's result \cite{BochnerVectorFieldsAndRic} for holomorphic volume forms: if the scalar curvature is nonnegative, then every holomorphic volume form is parallel, see also \cite{GauduchonFibresHermitiensEndomorphsimRicciNonnegative}. As a consequence of Yau's theorem \cite{YauRicciCurvatureCompactKaehler}, $K3$-surfaces provide many examples of manifolds which admit Ricci-flat metrics, and hence a parallel volume form.

On the other hand, for $1 \leq p <n$, there is the following stronger rigidity result: if every holomorphic $p$-form on a closed connected K\"ahler manifold $M$ is parallel and $h^{p,0}(M)=\binom{n}{p},$ then $M$ is isometric to a complex torus, see also Remark \ref{TorusRigidity}. \vspace{2mm}

It is possible to prove Theorem \ref{MainTheoremHolomForms} via established paths in the literature. If the K\"ahler curvature operator is $p(2n-p)$-positive, then the manifold has $BC_p$-positive curvature and Ni's result \cite[Corollary 4.4]{NiFundamentalGroupRationalConnectedness} implies $h^{p,0}=0.$ In \cite{NiFundamentalGroupRationalConnectedness}, the strategy is to consider the comass of a holomorphic form. This technique is particularly powerful as it provides means to restrict to decomposable forms for key curvature computations. A similar idea is used in \cite[Theorem 5.2]{ChuLeeZhuKaehlerWithNonnegMixedCurv} to prove vanishing of holomorphic forms for K\"ahler manifolds with quasi-positive mixed curvatures. 

In order to prove that all holomorphic $p$-forms are parallel provided the K\"ahler curvature operator is $p(2n-p)$-nonnegative, one may use Zhang-Zhang's structure theorem \cite[Theorem 4.2]{ZhangZhangCompactKaehlerPartiallySemiPositiveCurvature}, which relies on MRC fibrations. In order to apply it, one notes that $p S_{2,-\frac{p+1}{2},p}(\Sigma)=\tr_{\mathfrak{u}(\Sigma^{\perp})^{\perp}}(\mathcal{R}) \geq s_{p(2n-p)}(\mathcal{R}),$ where $\Sigma$ is a complex $p$-dimensional plane in $T^{1,0}_pM.$ A related result is due to Zhang in the appendix of Bei's work \cite{BeiSimplyConnectednessKaehlerManifolds}. In particular, \cite[Theorem A.2]{BeiSimplyConnectednessKaehlerManifolds} proves that all holomorphic $p$-forms are parallel provided $S_p(\Sigma)=\tr_{\mathfrak{u}(\Sigma)}(\mathcal{R}) \geq s_{p^2}(\mathcal{R}) \geq 0.$ The proof also relies on MRC fibrations and the authors ask if there is a direct Bochner-type argument which avoids MRC fibrations. This is the approach we explain here. 

\begin{remark*}
    \normalfont
    A different Bochner-type approach to vanishing and rigidity results for holomorphic forms in the context of holomorphic sectional curvature is discussed in \cite{ZhangZhangKaehlerNonnegHolomSectCurv}. However, the classes of closed K\"ahler manifolds with nonnegative holomorphic sectional curvature and $p(2n-p)$-nonnegative K\"ahler curvature operators are very different. For example, one may perturb the Fubini-Study metric on $\mathbb{CP}^n$ so that it has one of the curvature conditions but not the other, with the exception that nonnegative holomorphic sectional curvature implies nonnegative scalar curvature. In fact, products of the $k$-th Hirzebruch surface with the torus $T^{n-2}$ admit a metric of nonnegative holomorphic sectional curvature, since the Hirzebruch surfaces have a metric of positive holomorphic sectional curvature due to Hitchin \cite{HitchingCurvatureRationalSurfaces}, but if $k \geq 2,$ Chern-Weil theory and the adjunction formula imply that they do not admit a metric with $p(2n-p)$-nonnegative curvature operator for $1 \leq p < n.$ On the other hand, products of Riemann surfaces of genus $g \geq 2$ with $\mathbb{CP}^{n-1}$ have metrics with $p(2n-p)$-nonnegative curvature operators for $2 \leq p \leq n$ but do not admit nonnegative holomorphic sectional curvature as they admit non-trivial holomorphic $1$-forms with zeros, which hence cannot be parallel.
\end{remark*}

The starting point for the proofs of Theorems \ref{MainTheoremN11Forms} and \ref{MainTheoremHolomForms} is the basic formula
\begin{align*}
\nabla^2_{Z_a, \overline{Z_a}} | \varphi|^2 = | \nabla_{Z_a} \varphi|^2 + |\nabla_{\overline{Z_a}} \varphi|^2 + g( R(Z_a, \overline{Z_a}) \varphi, \bar{\varphi}) + 2 \operatorname{Re} g( \nabla^2_{Z_a, \overline{Z_a}} \varphi, \bar{\varphi})
\end{align*}
for any form $\varphi$ on $M.$ As a consequence, for a holomorphic form $\varphi$ we construct in Proposition \ref{WeightedBochnerFormulaHolomorphicForms} a skew-Hermitian endomorphism $H \in \mathfrak{u}(TM)$ with eigenvalues $\sqrt{-1} h_a$ such that 
\begin{align*}
    \sum_a h_a \nabla^2_{Z_a, \overline{Z_a}} | \varphi|^2 & = \sum_{a} h_a | \nabla_{Z_a} \varphi|^2 + \sqrt{-1} g( \mathcal{R}(H)\varphi, \bar{\varphi}) \\
    & \geq \sum_{a} h_a | \nabla_{Z_a} \varphi|^2 + |\varphi|^2 s_{p(2n-p)}(\mathcal{R})
\end{align*}
on $\{p \in M \ | \ \varphi_p \neq 0 \}$ and the strong maximum principle implies that $\varphi$ is parallel provided $s_{p(2n-p)}(\mathcal{R}) \geq 0.$ If the holomorphic form is decomposable, the weighted operator agrees with the operator in 
\cite[Lemma 5.1]{ChuLeeZhuKaehlerWithNonnegMixedCurv}, which is obtained via the comass-argument using the parameters $(\alpha,\beta)=(2,-\frac{p+1}{2})$.

In contrast, for a general $(p,q)$-form the terms $|\nabla_{\overline{Z_a}} \varphi|^2 + g( \varphi, \overline{ \nabla^2_{Z_a, \overline{Z_a}} \varphi})$ do not vanish but after summation over $a=1, \ldots, n$ become a divergence term. Integration therefore yields 
\begin{align*}
    0= \|\nabla^{1,0}\varphi\|_{L^2}^2
- \|\nabla^{0,1}\varphi\|_{L^2}^2 + \int_M \sqrt{-1} g((J\circ\Ric)\varphi,
\bar{\varphi}) dV_g
\end{align*}
and as a consequence we obtain the family of integral Bochner formulas 
\begin{align*}
    0=& \ (2-\sigma)\|\nabla^{1,0}\varphi\|_{L^2}^2
+\sigma\|\nabla^{0,1}\varphi\|_{L^2}^2 \\
& \ +\int_M g\left(
\operatorname{Ric}_L(\varphi)
+(1-\sigma)\sqrt{-1}(\mathcal{R}(J))\varphi,
\bar\varphi
\right) dV_g
\end{align*}
for harmonic forms $\varphi$ in Lemma \ref{LemmaBochnerFormulas}, where $\Ric_L(\varphi)$ is the curvature term of the Lichnerowicz Laplacian, see section \ref{SectionPreliminaries}. Corollary \ref{CurvatureTermFamilyBochner} proves that 
\begin{align*}
        g\left(
\operatorname{Ric}_L(\varphi)
+\sqrt{-1}(1-\sigma)(\mathcal{R}(J))\varphi,
\bar\varphi
\right) = \tr (\mathcal{R}  \mathcal{B}_{\varphi, \sigma}),
\end{align*} 
where $\mathcal{B}_{\varphi, \sigma} \colon \Lambda^{1,1}_{\R}TM \to \Lambda^{1,1}_{\R}TM$ is a self-adjoint operator which encapsulates the Lie-theoretic information induced by the action of $\mathfrak{u}(TM)$ on $(p,q)$-forms. We are now in the position to use the Thorpe trick techniques of \cite{WinkThorpeTrickForBochner, WinkVanishingN11}, 
\begin{align*}
    \tr (\mathcal{R} \mathcal{B}_{\varphi, \sigma} ) = \tr (\mathcal{R} ( \mathcal{B}_{\varphi, \sigma} + \hat{\eta} ))
\end{align*}
for every $\eta \in \Lambda^{2,2}_{\R}T^*M,$ and the Duality Theorem \ref{DualityTheorem} explains how a suitable choice of $\eta \in \Lambda^{2,2}_{\R}T^*M$ yields $\tr (\mathcal{R} \mathcal{B}_{\varphi, \sigma} ) \geq 0$ in terms of $k$-nonnegativity conditions of $\mathcal{R}.$ In Section \ref{SectionN11Forms} we use a normal form for primitive $(n-1,1)$-forms to determine $\eta$ explicitly and prove Theorem \ref{MainTheoremN11Forms}. 

With regard to the question of whether or not $T^{n-2} \times \mathbb{CP}^2$, which has $(n^2-4)$-nonnegative K\"ahler curvature operator and $h^{n-1,1}=1$, provides a geometrically sharp obstruction to improving Theorem \ref{MainTheoremN11Forms}, we note that Example \ref{ExampleAlgebraicRestrictions} provides an $(n^2-4)$-positive algebraic K\"ahler curvature operator $\mathcal{R}$ with $\tr(\mathcal{R} \mathcal{B}_{\varphi, \sigma})<0.$ In particular, in order to prove an analog of Theorem \ref{MainTheoremN11Forms} for $(n^2-4)$-nonnegative K\"ahler curvature operators, methods beyond the proof of Theorem \ref{MainTheoremN11Forms} are required.
\vspace{2mm}

\textbf{AI disclosure.} We used OpenAI's and Anthropic's frontier models. An LLM first suggested Remark \ref{SplittingConnectionLaplacian} to improve the results obtained in \cite{WinkVanishingN11} for primitive $(n-1,1)$-forms. The strategy for the proof of Corollary \ref{PrimitiveN11Forms} was then clear to the authors and an LLM was used as an assistive tool to carry out computations. In order to control holomorphic forms, an LLM first suggested using L. Ni's notion of $BC_p$-curvature to prove vanishing of holomorphic forms, \cite[Corollary 4.4]{NiFundamentalGroupRationalConnectedness}, and the splitting theorem in Zhang-Zhang's dichotomy \cite[Theorem 4.2]{ZhangZhangCompactKaehlerPartiallySemiPositiveCurvature} to prove the corresponding rigidity theorem. In a search for a short independent argument, an LLM suggested the weighted Bochner identity in Proposition \ref{WeightedBochnerFormulaHolomorphicForms}.

In the final presentation, the ideas behind Proposition \ref{WeightedBochnerFormulaHolomorphicForms} are also used in section \ref{SectionFamilyBochnerFormulas} to provide a clean and transparent derivation of the relevant Bochner formulas, and in particular of Lemma \ref{LemmaBochnerFormulas}, which provides the key tool to improve the results in \cite{WinkVanishingN11} for primitive $(n-1,1)$-forms. 

The manuscript was entirely written by the authors and does not contain code generated by an LLM.\vspace{2mm}

\textbf{Acknowledgments.} XL is supported in part by NSF-DMS \#2553660 and a start-up grant at Auburn University.

MW is partially supported by travel grant SFI-MPS-TSM-00026032 funded by the Simons Foundation International and administered by the Simons Foundation.

\section{Preliminaries}
\label{SectionPreliminaries}

\subsection{Lie algebra actions.} 
\label{SectionLieAlgebraActions} 
Let $(V,g,J)$ be a Euclidean vector space with a compatible almost complex structure. Define an inner product on $\Lambda^pV$ as follows: if $e_1, \ldots, e_{2n}$ is an orthonormal basis for $V,$ then declare $\{ e_{i_1} \wedge \ldots \wedge e_{i_p}\}_{1 \leq i_1 < \ldots < i_p \leq 2n}$ to be an orthonormal basis for $\Lambda^pV.$ With this convention, the identification of $\Lambda^2V$ with $\mathfrak{so}(V)$ via 
\begin{align*}
    (X \wedge Y)Z = g(X,Z)Y - g(Y,Z)X
\end{align*}
becomes an isometry by considering the inner product on $\mathfrak{so}(V)$ given by $g(L_1, L_2) = - \frac{1}{2} \tr(L_1 \circ L_2).$ Furthermore, we have the induced identification of $\Lambda^{1,1}_{\R}V$ with $\mathfrak{u}(V)$ and the induced action on $\Lambda^pV^*$ is given by
\begin{align*}
    (L \cdot \varphi)(X_1, \ldots, X_p) = - \sum_{i=1}^p \varphi(X_1, \ldots, L X_i, \ldots, X_p).
\end{align*}
By convention, we may write $L\varphi = L \cdot \varphi$ for the Lie algebra action. 

Let $e_1, \ldots, e_n,$ $f_1=Je_1, \ldots, f_n=Je_n$ be an adapted orthonormal basis for $(V,g,J).$ We extend $g$ bilinearly to $V \otimes \C.$ The vectors $Z_1, \ldots, Z_n$ defined by
\begin{align*}
    Z_i = \frac{1}{\sqrt{2}} ( e_i - \sqrt{-1} f_i) 
\end{align*}
form a unitary basis for $V^{1,0},$ that is, $g(Z_i, \overline{Z_j})=\delta_{ij}.$ Moreover, 
\begin{align*}
R_{ij} &=\frac{1}{\sqrt{2}}( e_i \wedge e_j + f_i \wedge f_j), && 1 \leq i<j \leq n,\\
I_{ij} &=\frac{1}{\sqrt{2}}(e_i \wedge f_j+e_j \wedge f_i), && 1 \leq i<j \leq n, \\
I_{ii} &=e_i \wedge f_i, && 1 \leq i \leq n
\end{align*}
is an orthonormal basis for $\mathfrak{u}(V).$ From the above definitions it is straightforward to check that, for example, 
\begin{align*}
    I_{ii} Z_j = \sqrt{-1} \delta_{ij} Z_i \ \text{ and } \ I_{ii} Z^j = - \sqrt{-1} \delta_{ij} Z^i.
\end{align*}

\subsection{Algebraic curvature operators}
\label{SectionAlgebraicCurvatureOperators}
For an algebraic curvature tensor $R$ on $(V,g,J)$ and $\varphi \in \Lambda^kV^*$ define the curvature term of the Lichnerowicz Laplacian by
\begin{align*}
    \Ric_L(\varphi)(X_1, \ldots, X_k) = \sum_{i=1}^k \sum_{j=1}^{2n} (R(X_i,e_j)\varphi)(X_1, \ldots, e_j, \ldots, X_k),
\end{align*}
where $e_1, \ldots, e_{2n}$ is an orthonormal basis for $V$ and $R(X,Y)$ acts on $\varphi$ via the induced representation of $\mathfrak{so}(V)$ on forms. 

\begin{remark}
    \normalfont
    The name $\Ric_L$ stems from the fact that $\Ric_L$ acts as the Ricci endomorphism on $\Lambda^1V^*$ or, if $R$ is K\"ahler, as $\sqrt{-1} J \circ \Ric$ on $\Lambda^{p,0}V^*.$ These observations are due to Bochner \cite{BochnerVectorFieldsAndRic}. The index $L$ is short for {\em Lichnerowicz}.
\end{remark}

In addition, an algebraic curvature tensor $R$ induces the (Riemannian) curvature operator $\mathcal{R} \colon \Lambda^2V \to \Lambda^2V$ by
\begin{align*}
    g( \mathcal{R}(X \wedge Y), Z \wedge W) = R(X,Y,Z,W).
    \end{align*}
If $R$ is K\"ahler, then $\mathcal{R}$ vanishes on the complement of $\Lambda^{1,1}_{\R}V$ and we denote by $\mathcal{R}$ the induced K\"ahler curvature operator $\mathcal{R} \colon \Lambda^{1,1}_{\R}V \to \Lambda^{1,1}_{\R}V.$ 

Similarly, $\eta \in \Lambda^4V^*$ induces the $4$-form operator $\hat{\eta} \colon \Lambda^2V \to \Lambda^2V$ by
\begin{align*}
    g(\hat{\eta}(X \wedge Y), Z \wedge W) = \eta( X, Y, Z, W),
\end{align*}
and if $\eta \in \Lambda^{2,2}_{\R}V^*,$ then it induces $\hat{\eta} \colon \Lambda^{1,1}_{\R}V \to \Lambda^{1,1}_{\R}V.$

For $\varphi \in \Lambda^{p,q}V^{*},$ the action operator $\mathcal{A}_{\varphi} \colon \Lambda^{1,1}_{\R}V \to \Lambda^{1,1}_{\R}V$ was introduced in \cite[Definition 2.1]{WinkVanishingN11} by 
\begin{align*}
    g(\mathcal{A}_{\varphi}(\alpha), \beta) = \operatorname{Re} g( \alpha \cdot \varphi, \overline{ \beta \cdot \varphi})
\end{align*}
for all $\alpha, \beta \in \Lambda^{1,1}_{\R}V \cong \mathfrak{u}(V).$ It was observed in \cite[Proposition 2.3]{WinkVanishingN11} that 
\begin{align}
\label{ThorpeTrick}
     g( \Ric_L(\varphi), \overline{\varphi}) = \tr( \mathcal{R} \mathcal{A}_{\varphi}) = \tr (\mathcal{R} (\mathcal{A}_{\varphi} + \hat{\eta}))
\end{align}
for every $\varphi \in \Lambda^{p,q}V^*,$ $\mathcal{R} \in \Sym^2_B(\mathfrak{u}(V))$ and $\eta \in \Lambda^{2,2}_{\R} V^{*}$ as algebraic K\"ahler curvature operators are orthogonal to operators induced by $(2,2)$-forms, see \cite{AlekseevskiRiemannExceptionalHolonomy}, \cite[Proposition 2.1]{NagyConnectionsWithTorsion} or \cite[Section 1.2]{AVCGHamiltonian2Forms}.

\subsection{The Lichnerowicz Laplacian on K\"ahler manifolds.} Let $(M,g,J)$ be a K\"ahler manifold. We are going to use the convention 
\begin{align*}
    R(X,Y)Z= \nabla_Y \nabla_X Z - \nabla_X \nabla_Y Z + \nabla_{[X,Y]}Z
\end{align*}
for the curvature tensor. In particular, if $Z_1, \ldots, Z_n$ is a unitary basis, then the Ricci endomorphism satisfies
\begin{align*}
    \Ric = \sqrt{-1} \sum_{a=1}^n R(Z_a, \overline{Z_a})J.
\end{align*}

If $\varphi$ is a differential form on $M,$ then it satisfies the Bochner-Weitzenb\"ock formula 
\begin{align*}
    \Delta \varphi = \nabla^*\nabla \varphi + \Ric_{L}(\varphi).
\end{align*}
If $\varphi$ is harmonic, $\Delta \varphi =0,$ then
\begin{align*}
    \Delta \frac{1}{2} | \varphi|^2 = | \nabla \varphi|^2 + g( \Ric_L( \varphi), \bar{\varphi}).
\end{align*}
In particular, if $g( \Ric_L( \varphi), \bar{\varphi}) \geq 0$ and $M$ is closed, then $\varphi$ is parallel by the maximum principle. This is the basic principle of the Bochner technique. In the following, we are going to derive more refined Bochner-Weitzenb\"ock formulas for $(p,q)$-forms and prove vanishing and rigidity theorems.

\section{A family of Bochner formulas for harmonic forms}
\label{SectionFamilyBochnerFormulas}

Let $(M,g)$ be a K\"ahler manifold. We may decompose the covariant derivative into its $(1,0)$- and $(0,1)$-parts. This also induces connections on the vector bundle of $(p,q)$-forms
\begin{align*}
    \nabla^{1,0} & \colon \Gamma(\Lambda^{p,q}T^*M)
\to \Gamma((T^{1,0}M)^* \otimes \Lambda^{p,q}T^*M), \\    \nabla^{0,1} & \colon \Gamma(\Lambda^{p,q}T^*M)
\to \Gamma((T^{0,1}M)^*\otimes \Lambda^{p,q}T^*M)
\end{align*}
which satisfy $\nabla = \nabla^{1,0} + \nabla^{0,1}.$ In a local unitary frame, these are given by
\begin{equation*}
\nabla^{1,0}\varphi
=\sum\nolimits_a Z^a\otimes\nabla_{Z_a}\varphi
\text{ and } 
\nabla^{0,1}\varphi
=\sum\nolimits_a\bar Z^a\otimes\nabla_{\bar Z_a}\varphi
\end{equation*}
for a section $\varphi \in \Gamma(\Lambda^{p,q}T^*M).$ 

\begin{lemma}
\label{IntroducingCurvature}
    Every $(p,q)$-form $\varphi$ on a closed K\"ahler manifold satisfies
\begin{align*}
    0= \|\nabla^{1,0}\varphi\|_{L^2}^2
- \|\nabla^{0,1}\varphi\|_{L^2}^2 + \int_M \sqrt{-1} g((J\circ\Ric)\varphi,
\bar{\varphi}) dV_g.
\end{align*}
\end{lemma}
\begin{proof}
    Let $p \in M$ and let $e_1, \ldots, e_n, f_1, \ldots, f_n$ be an adapted orthonormal basis for $T_pM.$ Extend $e_a$ by parallel transport along radial geodesics and set $f_a=Je_a.$ As $J$ is parallel, it follows that $\nabla_V e_a = \nabla_V f_a=0$ at $p$ and for every $V \in T_pM$. Consequently we also have
\begin{align*}
    \nabla_{Z_a}\bar Z_b=0
\text{ and } \nabla_{\bar Z_a}Z_b=0 
\end{align*}
at $p \in M$. Then 
\begin{align*}
    \nabla_{Z_a}|\varphi|^2 & = g( \nabla_{Z_a} \varphi, \bar{\varphi}) + g(\varphi, \overline{\nabla_{\overline{Z_a}}\varphi}), \\
    \nabla_{\overline{Z_a}} \nabla_{Z_a} | \varphi|^2 & = g( \nabla_{\overline{Z_a}} \nabla_{Z_a} \varphi, \bar{\varphi}) + | \nabla_{Z_a} \varphi|^2 + |\nabla_{\overline{Z_a}} \varphi|^2 + g( \varphi, \overline{ \nabla_{Z_a} \nabla_{\overline{Z_a}} \varphi}) 
\end{align*}
at $p \in M$. As the Hessian is symmetric on functions, this proves
\begin{equation}
\label{SecondDerivatives}
    \nabla^2_{Z_a, \overline{Z_a}} | \varphi|^2 = | \nabla_{Z_a} \varphi|^2 + |\nabla_{\overline{Z_a}} \varphi|^2 + g( R(Z_a, \overline{Z_a}) \varphi, \bar{\varphi}) + 2 \operatorname{Re} g( \nabla^2_{Z_a, \overline{Z_a}} \varphi, \bar{\varphi}).
\end{equation}
If we define the vector field $V \in \Gamma(T^{1,0}M)$ by
\begin{align*}
    g(V,\overline{X})=g(\nabla_{\overline{X}} \varphi, \bar{\varphi})
\end{align*}
for all $X \in T^{1,0}M,$ then $V= \sum_a g(\nabla_{\overline{Z_a}} \varphi, \bar{\varphi}) Z_a,$ and since $\nabla_{\overline{Z_a}}V \in T^{1,0}M,$ we have 
\begin{align*}
     \operatorname{div} V & = \sum_{a=1}^n \left( g(\nabla_{Z_a}V, \overline{Z_a}) + g(\nabla_{\overline{Z_a}}V, Z_a) \right) \\
     & = \sum_{a=1}^n Z_a \left( g(\nabla_{\overline{Z_a}}\varphi, \bar{\varphi}) \right) \\
     & = \sum_{a=1}^n g( \nabla_{Z_a} \nabla_{\overline{Z_a}}\varphi, \bar{\varphi}) + | \nabla^{0,1} \varphi|^2
\end{align*}
at $p \in M.$ Consequently, we have 
\begin{align*}
    \operatorname{div} V = \sum_{a=1}^n g( \nabla^2_{Z_a, \overline{Z_a}}\varphi, \bar{\varphi}) + | \nabla^{0,1} \varphi|^2.
\end{align*}
Hence, summation over $a=1, \ldots, n$ in \eqref{SecondDerivatives}, integration and Stokes' theorem applied to $\operatorname{Re} V$ yield the claim.
\end{proof}

\begin{remark}
\label{ExpressionsForJRicEndomorphism}
    \normalfont
    Note that $Z_a\wedge\bar Z_a =\sqrt{-1} I_{aa}$ implies  
    \begin{align*}
        \sqrt{-1}(J\circ\Ric) & = \sum_a R(Z_a, \bar{Z}_a) = \sum_a \mathcal{R}(Z_a \wedge \bar{Z}_a) \\
        & = \sqrt{-1} \sum_a  \mathcal{R} (I_{aa})  = \sqrt{-1} \mathcal{R}(J).
    \end{align*}
\end{remark}

\begin{lemma}
\label{LemmaBochnerFormulas}
Let $M$ be a closed K\"ahler manifold and $\sigma \in \R.$ If $\varphi$ is a harmonic $(p,q)$-form, then 
\begin{align*}
    0=& \ (2-\sigma)\|\nabla^{1,0}\varphi\|_{L^2}^2
+\sigma\|\nabla^{0,1}\varphi\|_{L^2}^2 \\
& \ +\int_M g\left(
\operatorname{Ric}_L(\varphi)
+(1-\sigma)\sqrt{-1}(\mathcal{R}(J))\varphi,
\bar\varphi
\right) dV_g.
\end{align*}
\end{lemma}
\begin{proof}
    Let $\varphi$ be a differential form on $M$. It satisfies the Bochner-Weitzenb\"ock formula $\Delta \varphi = \nabla^*\nabla \varphi + \Ric_L(\varphi)$. Consequently, if $\varphi$ is harmonic, $\Delta \varphi=0,$ integration yields
    \begin{align*}
        0 & = \| \nabla \varphi \|^2_{L^2} + \int_M g(\Ric_L(\varphi),\bar{\varphi}) dV_g \\
        & = \| \nabla^{1,0} \varphi \|^2_{L^2} +\| \nabla^{0,1} \varphi \|^2_{L^2} + \int_M g(\Ric_L(\varphi),\bar{\varphi}) dV_g
    \end{align*}
and Lemma \ref{IntroducingCurvature} implies the claim.
\end{proof}

\begin{remark}
    \label{SplittingConnectionLaplacian}
    \normalfont
     If $\varphi$ is a $(p,q)$-form on a K\"ahler manifold $M$, then
\begin{equation*}
\left((\nabla^{0,1})^*\nabla^{0,1}- (\nabla^{1,0})^*\nabla^{1,0} \right)\varphi
=\sqrt{-1} \left(J\circ\Ric \right)\varphi,
\end{equation*}
where $(\nabla^{1,0})^*$ and $(\nabla^{0,1})^*$ are the formal $L^2$-adjoints. Moreover, the identity $\nabla^*\nabla = (\nabla^{0,1})^*\nabla^{0,1} + (\nabla^{1,0})^*\nabla^{1,0}$ and the general Bochner-Weitzenb\"ock formula yield an alternative proof of Lemma \ref{LemmaBochnerFormulas}.
\end{remark}

\begin{remark}
\label{HolomorphicFormsWeightedDifferentialIdentity}
    \normalfont
    Finally, we note a consequence of \eqref{SecondDerivatives} for holomorphic forms. If $H \in \operatorname{End}(T^{1,0}M)$ is Hermitian such that $H(Z_a)=h_a Z_a$ for $a=1, \ldots, n,$ then summation over $a=1, \ldots, n$ in \eqref{SecondDerivatives} and Remark \ref{ExpressionsForJRicEndomorphism} show for holomorphic forms
\begin{align*}
     \tr_{H} \nabla^{1,1} |\varphi|^2  : & = \tr_{\C} ( H \circ \Hess_{\C}  |\varphi|^2 )  = \sum_a h_a \nabla^2_{Z_a, \overline{Z_a}} | \varphi|^2 \\
     & = \sum_{a} h_a | \nabla_{Z_a} \varphi|^2 + \sqrt{-1} g( \mathcal{R}( \sum_a h_a I_{aa} ) \cdot \varphi, \bar{\varphi}),
\end{align*}
where $\Hess_{\C}$ denotes the endomorphism corresponding to the complex Hessian.

By choosing a suitable operator $H,$ we will use this identity to obtain an $H$-weighted Bochner formula with improved properties of the curvature term in Proposition \ref{WeightedBochnerFormulaHolomorphicForms}. 
\end{remark}

\section{Algebraic Identities for K\"ahler Curvature Operators}

The goal of this section is to represent the curvature terms of the Bochner formulas in section \ref{SectionFamilyBochnerFormulas} as an inner product of an operator on $\mathfrak{u}(n)$ with the K\"ahler curvature operator.

\begin{definition}
\label{DefinitionMoment}
(a) For a $(p,q)$-form $\varphi$ define 
$\mu_\varphi\in\mathfrak{u}(V)$ by
\begin{equation*}
g(\Xi,\mu_\varphi) = \sqrt{-1} g(\Xi \cdot \varphi,\bar\varphi)
\end{equation*}
for every $\Xi\in\mathfrak{u}(V).$

(b) For $\mu\in\mathfrak{u}(V)$ define
$\mathcal{J}_{\mu} \colon \mathfrak{u}(V) \to \mathfrak{u}(V)$ by
\begin{equation*}
\mathcal{J}_{\mu}(\Xi)
= -\frac12 J \circ (\Xi \circ \mu+\mu \circ \Xi)
\end{equation*}
for all $\Xi \in \mathfrak{u}(V).$

(c) For $\mu\in\mathfrak{u}(V)$ define $L_{\mu} \colon \mathfrak{u}(V) \to \mathfrak{u}(V)$ by
\begin{align*}
    L_{\mu}( \Xi ) = \mu \circ \Xi \circ \mu^* = - \mu \circ \Xi \circ \mu
\end{align*}
for all $\Xi \in \mathfrak{u}(V).$
\end{definition}

Note that $g(\sqrt{-1}\Xi\varphi,\bar\varphi) = g(\varphi,\overline{\sqrt{-1}\Xi\varphi})$ and thus $\mu_{\varphi}$ is well-defined. As endomorphisms $\Xi \in \mathfrak{u}(V)$ are skew-symmetric and commute with $J,$ it follows that $\mathcal{J}_{\mu}$ is well-defined and self-adjoint. Similarly, $L_{\mu}$ is self-adjoint.

\begin{proposition}
    \label{RicciAsTrace}
Let $\mathcal{R} \in \Sym^2_B(\mathfrak{u}(V)).$ 

(a) For every $\mu\in\mathfrak{u}(V)$ we have
\begin{equation*}
g\left(\mathcal{R}(J),\mu\right)= g\left(J\circ\Ric,\mu\right) = \tr_{\mathfrak{u}(V)}(\mathcal{R}\mathcal{J}_{\mu})
\end{equation*}
and consequently every $(p,q)$-form $\varphi$ satisfies 
\begin{equation*}
\sqrt{-1} g\left((\mathcal{R}(J))\varphi,\bar\varphi\right) =\tr_{\mathfrak{u}(V)}\left(\mathcal{R}\mathcal{J}_{\mu_\varphi}\right).
\end{equation*}

(b) For every $\mu\in\mathfrak{u}(V)$ we have
\begin{equation*}
\tr_{\mathfrak{u}(V)}( \mathcal{R} L_{\mu}) = g( \mathcal{R}( \mu), \mu ).
\end{equation*}
\end{proposition}
\begin{proof}
    As $\mu \in \mathfrak{u}(V)$ is skew-symmetric and commutes with $J$, there exists an adapted orthonormal basis $e_1, \ldots, e_n, f_1, \ldots, f_n$ for $V$ such that $\mu = \sum_i m_i I_{ii}.$ Thus, $e_i, f_i$ are eigenvectors of $-(J \circ \mu)$ with eigenvalues $m_i.$ 
    
    (a) Using 
    \begin{align}
    \label{FormulaForJordanMoment}
        \mathcal{J}_{\mu}(\Xi)= - \frac{1}{2} \left( \Xi \circ (J \circ \mu) + (J \circ \mu) \circ \Xi \right),
    \end{align}
    we obtain for $v \in \operatorname{span}\{e_i,f_i\}$ that $(\mathcal{J}_{\mu}(I_{ii}))(v)=\frac{1}{2}(m_i I_{ii}v + m_i I_{ii}v) = m_i I_{ii}v$
    and consequently $\mathcal{J}_{\mu}(I_{ii})=m_i I_{ii}$ as $\mathcal{J}_{\mu}(I_{ii})$ vanishes on the orthogonal complement.

    Similarly, note that both $R_{ij}$ and $I_{ij}$ map $\operatorname{span}\{e_i,f_i\}$ into $\operatorname{span}\{e_j,f_j\}$ and vice versa. Thus, if $v \in \operatorname{span}\{e_i,f_i\}$ and $\Xi= I_{ij}, R_{ij},$ then we conclude from \eqref{FormulaForJordanMoment} that $\mathcal{J}_{\mu}(\Xi)v=\frac{1}{2} (m_i \Xi v+m_j\Xi v) =\frac{m_i+m_j}{2}\Xi v.$
Overall, we obtain 
\begin{align}
    \mathcal{J}_{\mu}(I_{ii})&=m_iI_{ii}, \notag \\
\mathcal{J}_{\mu}(R_{ij})&=\frac{m_i+m_j}{2}R_{ij}, \label{JordanMomentInBasis} \\
\mathcal{J}_{\mu}(I_{ij})&=\frac{m_i+m_j}{2}I_{ij}. \notag
\end{align}

Using the K\"ahler identities and the algebraic Bianchi identity, we obtain
\begin{align*}
    g(\mathcal{R}(R_{ij}),R_{ij}) + g( \mathcal{R}(I_{ij}),I_{ij}) &= 2 R(e_i, e_j, e_i, e_j) + 2 R(e_i, f_j, e_i, f_j) \\
    & = 2(R(e_i, e_j, f_i, f_j) - R(e_i,f_j,f_i,e_j)) \\
    & = 2R(e_i,f_i,e_j,f_j) = 2 g(\mathcal{R}(I_{ii}), I_{jj}).
\end{align*}
It follows that 
\begin{align*}
\tr_{\mathfrak{u}(V)}(\mathcal{R}\mathcal{J}_{\mu})
= & \ \sum_i m_i g( \mathcal{R}(I_{ii}),I_{ii}) \\
& \ +\sum_{i<j}\frac{m_i+m_j}{2}
\left(
g(\mathcal{R}(R_{ij}),R_{ij})
+g(\mathcal{R}(I_{ij}),I_{ij})
\right)\\
=& \ \sum_i m_i g( \mathcal{R}(I_{ii}),I_{ii})
+\sum_{i<j}(m_i+m_j) g( \mathcal{R}(I_{ii}),I_{jj}) \\
=& \ \sum_{i,j} m_i g( \mathcal{R}(I_{ii}),I_{jj}) \\
= & \ g( \mathcal{R}(\mu), J) = g( \mu, \mathcal{R}(J))
\end{align*}
and Remark \ref{ExpressionsForJRicEndomorphism} implies the claim.

(b) For $L_{\mu}$ we obtain
\begin{align*}
    L_{\mu}( I_{ii}) & = m_i^2 I_{ii}, \\ 
    L_{\mu}( R_{ij}) & =m_i m_j R_{ij}, \\
    L_{\mu}( I_{ij}) & = m_i m_j I_{ij}
\end{align*}
and thus an analogous computation yields
\begin{align*}
    \tr_{\mathfrak{u}(V)}(\mathcal{R} L_\mu)
= & \ \sum_i m_i^2 g( \mathcal{R}(I_{ii}),I_{ii})
+ 2 \sum_{i<j} m_i m_j g( \mathcal{R}(I_{ii}),I_{jj}) \\
= & \ \sum_{i,j} m_i m_j g( \mathcal{R}(I_{ii}),I_{jj}) 
=  \ g( \mathcal{R}(\mu), \mu).
\end{align*}
\end{proof}

\begin{remark}
    \label{TraceJMu}
    \normalfont
    Note that the identity operator on $\mathfrak{u}(V)$ is not an algebraic K\"ahler curvature operator for $n \geq 2$. Inspection of the above proof gives 
    \begin{align*}
        \tr( \mathcal{J}_{\mu} ) & = \sum_{i} m_i + \sum_{i < j} (m_i + m_j) = \sum_{i} m_i + (n-1) \sum_i m_i = n g(J, \mu), \\
        \tr( L_{\mu} ) & = \sum_i m_i^2 + 2 \sum_{i < j } m_i m_j = \sum_{i,j} m_i m_j = \left( \sum_i m_i \right)^2 = g(J, \mu)^2.
    \end{align*}
    Moreover, if $\varphi \in \Lambda^{p,q}V^*,$ then $J \cdot \varphi = - \sqrt{-1} (p-q) \varphi$ and thus 
    \begin{align*}
        g(J, \mu_{\varphi})=(p-q) | \varphi|^2.
    \end{align*}
\end{remark}

\begin{remark}
\normalfont 
Recall that, following \cite[Definition 2.1]{WinkVanishingN11}, we defined in section \ref{SectionAlgebraicCurvatureOperators} 
the action operator $\mathcal{A}_{\varphi} \colon \Lambda^{1,1}_{\R}V \to \Lambda^{1,1}_{\R}V$ with respect to a $(p,q)$-form $\varphi,$ with its key property for Bochner formulas being
\begin{align*}
     g( \Ric_L(\varphi), \overline{\varphi}) = \tr( \mathcal{R} \mathcal{A}_{\varphi}) = \tr (\mathcal{R} (\mathcal{A}_{\varphi} + \hat{\eta}))
\end{align*}
for every $\varphi \in \Lambda^{p,q}V^*,$ $\mathcal{R} \in \Sym^2_B(\mathfrak{u}(V))$ and $\eta \in \Lambda^{2,2}_{\R} V^{*}.$ 
\end{remark}

For applications of the family of Bochner formulas in Lemma \ref{LemmaBochnerFormulas} and the weighted identity for holomorphic forms in Remark \ref{HolomorphicFormsWeightedDifferentialIdentity}, we introduce the operators $\mathcal{B}_{\varphi, \sigma}$ and $\mathcal{C}_{\varphi}.$

\begin{definition}
\label{DefinitionOperators}
    Let $\varphi \in \Lambda^{p,q}V^*$ and $\sigma \in \R.$ Define  

    (a) $\mathcal{B}_{\varphi, \sigma} \colon \Lambda^{1,1}_{\R}V \to \Lambda^{1,1}_{\R}V$ by $\mathcal{B}_{\varphi, \sigma} = \mathcal{A}_{\varphi} + (1 - \sigma) \mathcal{J}_{\mu_{\varphi}}$ and

    (b) $\mathcal{C}_{\varphi} \colon \Lambda^{1,1}_{\R}V \to \Lambda^{1,1}_{\R}V$ by $\mathcal{C}_{\varphi} = 2 \mathcal{J}_{\mu_{\varphi}} - \frac{1}{|\varphi|^2} L_{\mu_{\varphi}},$ provided $\varphi \neq 0.$
\end{definition}

We observe some direct consequences of the definition. 

\begin{corollary}
\label{CurvatureTermFamilyBochner}
For every $\varphi \in \Lambda^{p,q}V^*,$ $\mathcal{R} \in \Sym^2_B(\mathfrak{u}(V)),$ $\sigma \in \R$ and $\eta \in \Lambda^{2,2}_{\R}V^*$ we have
\begin{align*}
        g\left(
\operatorname{Ric}_L(\varphi)
+\sqrt{-1}(1-\sigma)(\mathcal{R}(J))\varphi,
\bar\varphi
\right) = \tr (\mathcal{R} ( \mathcal{B}_{\varphi, \sigma} + \hat{\eta} )).
    \end{align*}
\end{corollary}
\begin{proof}
    This is a direct consequence of Definition \ref{DefinitionOperators}, Proposition \ref{RicciAsTrace} and \eqref{ThorpeTrick}, which is established in \cite[Proposition 2.3]{WinkVanishingN11}.
\end{proof}

\begin{proposition}
    For every nonzero $(p,q)$-form $\varphi$ we have 
    \begin{align*}
        \mathcal{C}_{\varphi} = 2 \mathcal{J}_{\mu_{\varphi}} - \frac{1}{|\varphi|^2} L_{\mu_{\varphi}} = | \varphi |^2 \left(  \id_{\mathfrak{u}(V)} - L_{J - \frac{1}{|\varphi|^2}\mu_{\varphi}}  \right).
    \end{align*}
\end{proposition}
\begin{proof}
    For every $\Xi \in \mathfrak{u}(V)$ we compute directly from Definition \ref{DefinitionMoment} that
        \begin{align*}
            | \varphi |^2 & \left(  \id_{\mathfrak{u}(V)}  - L_{J - \frac{1}{|\varphi|^2}\mu_{\varphi}}  \right)( \Xi) = \\
            & \hspace{10mm} =  | \varphi |^2 \Xi + | \varphi |^2 \left( \left(J - \frac{1}{|\varphi|^2}\mu_{\varphi} \right) \circ \Xi \circ \left( J - \frac{1}{|\varphi|^2}\mu_{\varphi} \right) \right) \\
            & \hspace{10mm} = - \mu_{\varphi} \circ \Xi \circ J - J \circ \Xi \circ \mu_{\varphi} + \frac{1}{|\varphi|^2} \mu_{\varphi} \circ \Xi \circ \mu_{\varphi} \\
            & \hspace{10mm} = 2 \mathcal{J}_{\mu_{\varphi}}(\Xi) - \frac{1}{|\varphi|^2} L_{\mu_{\varphi}}( \Xi)
        \end{align*}
        since $J$ commutes with $\Xi$ and $\mu_{\varphi}.$
\end{proof}

\begin{proposition}
    \label{BoundsForC}
    For every non-zero $\varphi \in \Lambda^{p,0}V^*$ we have 
    \begin{align*}
        0 \leq \mathcal{C}_{\varphi} \leq |\varphi|^2 \id_{\Lambda^{1,1}_{\R}V} \text{ and } \ \tr (\mathcal{C}_{\varphi})= p(2n-p) |\varphi|^2.
    \end{align*}
\end{proposition}
\begin{proof}
As in the proof of Proposition \ref{RicciAsTrace}, we may pick an adapted orthonormal basis for $\mathfrak{u}(V)$ such that $\mu = \sum_i m_i I_{ii}$ and the eigenvalues of $\mathcal{C}_{\varphi}$ are given by
\begin{align*}
    m_i + m_j- \frac{m_i m_j}{|\varphi|^2} = |\varphi|^2 \left( 1 - \left(1 - \frac{m_i}{|\varphi|^2} \right) \left(1 - \frac{m_j}{|\varphi|^2} \right) \right)
\end{align*}
for $i \leq j.$ With $I_{ii} Z^j = - \sqrt{-1} \delta_{ij} Z^i,$ it follows that $m_i = g( \mu_{\varphi}, I_{ii} )= g( \sqrt{-1} I_{ii} \cdot \varphi, \bar{\varphi}) \leq | \varphi|^2.$ Hence, all eigenvalues of $\mathcal{C}_{\varphi}$ are in the interval $[0, |\varphi|^2].$

For the trace notice that Remark \ref{TraceJMu} shows
\begin{align*}
    \tr (\mathcal{C}_{\varphi}) & = 2 \tr( \mathcal{J}_{\mu_{\varphi}}) - \frac{1}{|\varphi|^2} \tr(L_{\mu_{\varphi}}) = 2n g(J, \mu_{\varphi}) - \frac{1}{|\varphi|^2} g(J, \mu_{\varphi})^2 \\
    & = (2np - p^2) |\varphi|^2 = p(2n-p)|\varphi|^2.
\end{align*}
\end{proof}

\section{A Duality Theorem}
\label{SectionDualityTheorem}

The following Theorem, see also \cite[Corollary 2.4]{WinkVanishingN11}, describes the key mechanism for controlling the curvature term in the Bochner formulas in Lemma \ref{LemmaBochnerFormulas}, based on its description in Corollary \ref{CurvatureTermFamilyBochner}. 

Recall that for a self-adjoint operator $\mathcal{R} \in \Sym^2(\mathfrak{u}(V))$ with eigenvalues $\lambda_1 \leq \ldots \leq \lambda_{n^2}$ we define 
\begin{align*}
    s_k(\mathcal{R})=\lambda_1 + \ldots + \lambda_{\lfloor k \rfloor} + \left( k - \lfloor k \rfloor \right) \lambda_{\lfloor k \rfloor+1}.
\end{align*}

\begin{theorem}
\label{DualityTheorem}
    Let $\mathcal{B} \in \Sym^2(\mathfrak{u}(V)).$ Then the following are equivalent:
\begin{enumerate}
    \item For all $\mathcal{R} \in \Sym^2_B(\mathfrak{u}(V))$ with $s_k(\mathcal{R}) \geq0$ we have $\tr(\mathcal{R} \mathcal{B}) \geq 0.$
    \item There exists $\eta \in \Lambda^{2,2}_{\R}V^*$ such that
    \begin{align*}
        0 \leq \mathcal{B} + \hat{\eta} \leq \frac{\tr(\mathcal{B} + \hat{\eta})}{k} \id_{\Lambda^{1,1}_{\R}V}.
    \end{align*}
\end{enumerate}
Moreover, if (b) is satisfied and $\mathcal{R} \in \Sym^2_B(\mathfrak{u}(V))$, then $\tr(\mathcal{R} \mathcal{B}) \geq \frac{\tr(\mathcal{B}+\hat{\eta})}{k} s_k( \mathcal{R}).$     

In this case, if $\mathcal{B} + \hat{\eta} \neq 0$ and $s_k(\mathcal{R}) >0,$ then $\tr(\mathcal{R} \mathcal{B})>0$. If $\kappa \in \R$ and $s_k(\mathcal{R}) \geq k \kappa,$ then $\tr(\mathcal{R} \mathcal{B}) \geq \tr( \mathcal{B} + \hat{\eta} ) \kappa.$
\end{theorem}
\begin{proof}
    The claim follows as in the proof of \cite[Theorem 2.7]{WinkThorpeTrickForBochner}. Instead of \cite[Proposition 2.6]{WinkThorpeTrickForBochner} use the fact that the space of self-adjoint operators on $\mathfrak{u}(V)$ decomposes as 
    \begin{align*}
    \Sym^2(\mathfrak{u}(V)) = \Sym_B^2(\mathfrak{u}(V)) \oplus \widehat{\Lambda^{2,2}_\R V^*},
    \end{align*}
    see also \cite[Corollary 2.4 and Remark 2.5]{WinkVanishingN11}. Moreover, \cite[Remark 2.5]{WinkVanishingN11} respectively \cite[Lemma 2.5 (a)]{WinkThorpeTrickForBochner} establish the inequalities for the traces with the choice of $\eta$ as in (b).
\end{proof}

\begin{remark}
\label{NonnegativityWithStrictTraceImprovement}
    \normalfont
    For two self-adjoint operators $\mathcal{B}_1, \mathcal{B}_2 \in \Sym^2(\mathfrak{u}(V))$ we will write $\mathcal{B}_1 < \mathcal{B}_2$ if $g(\mathcal{B}_1(X),X) < g(\mathcal{B}_2(X),X)$ for all $X \neq 0.$

    If $\mathcal{B} \in \Sym^2(\mathfrak{u}(V))$ and there is $\eta \in \Lambda^{2,2}_{\R}V^*$ such that
    \begin{align*}
        0 \leq \mathcal{B} + \hat{\eta} < \frac{\tr(\mathcal{B} + \hat{\eta})}{k} \id_{\Lambda^{1,1}_{\R}V},
    \end{align*}
    then every $\mathcal{R} \in \Sym^2_B(\mathfrak{u}(V))$ with $s_k(\mathcal{R}) \geq 0$ and $\tr( \mathcal{R} \mathcal{B})=0$ is nonnegative, $\mathcal{R} \geq 0.$

    Indeed, pick $l > k$ such that $0 \leq \mathcal{B} + \hat{\eta} \leq \frac{\tr(\mathcal{B} + \hat{\eta})}{l} \id_{\Lambda^{1,1}_{\R}V}.$ Then Theorem \ref{DualityTheorem} implies 
    \begin{align*}
        0 = \tr( \mathcal{R}\mathcal{B} ) \geq \frac{\tr( \mathcal{B} + \hat{\eta})}{l} s_l(\mathcal{R}) \geq \frac{\tr( \mathcal{B} + \hat{\eta})}{l} s_k(\mathcal{R}) \geq 0,
    \end{align*}
    and in particular $s_l(\mathcal{R}) = 0.$ However, $\lambda_1 <0$ and $s_k(\mathcal{R}) \geq 0$ imply $\lambda_{\lceil k \rceil} >0$ and thus $s_l(\mathcal{R}) > 0$ for $l >k.$ 
\end{remark}

As a direct consequence of Theorem \ref{DualityTheorem} and  Proposition \ref{BoundsForC} we have 
\begin{corollary}
\label{CurvatureEstimateHolomForms}
    If $1 \leq p \leq n$, $0 \neq \varphi \in \Lambda^{p,0}V^*$ and $\mathcal{R} \in \Sym_B^2(\mathfrak{u}(V)),$ then 
    \begin{align*}
        \tr( \mathcal{R} \mathcal{C}_{\varphi} ) \geq |\varphi|^2 s_{p(2n-p)}(\mathcal{R}).
    \end{align*}
\end{corollary}

\section{Holomorphic Forms}

\begin{proposition}
\label{WeightedBochnerFormulaHolomorphicForms}
     Let $\varphi$ be a holomorphic $p$-form on a K\"ahler manifold $M.$ On $\mathcal{U}_{\varphi} = \{ p \in M \ | \ \varphi_p \neq 0 \}$ define $H = 2 J - \frac{1}{|\varphi|^2} {\mu_{\varphi}} \in \mathfrak{u}(TM).$ 
     
     For every $p \in \mathcal{U}_{\varphi}$ there is an orthonormal basis for $\mathfrak{u}(T_pM)$ such that $\mu_{\varphi} = \sum_i m_i I_{ii}$, $H= \sum_i h_i I_{ii}$ with $h_i = 2 - \frac{m_i}{|\varphi|^2}$ and 
    \begin{align*}
        \tr_{- J \circ H} \nabla^{1,1} |\varphi|^2 
        = & \ \sum_a h_a \nabla^2_{Z_a, \overline{Z_a}} | \varphi|^2 \\
        = & \ \sum_i h_i | \nabla_{Z_i} \varphi |^2+ \tr \left( \mathcal{R}  \mathcal{C}_{\varphi} \right),
    \end{align*}
    where $\mathcal{C}_{\varphi}= 2 \mathcal{J}_{\mu_{\varphi}} - \frac{1}{|\varphi|^2} L_{\mu_{\varphi}}$ as in Definition \ref{DefinitionOperators}.
    
    Moreover, $\tr_{- J \circ H} \nabla^{1,1}$ is uniformly elliptic on $\mathcal{U}_{\varphi}.$
\end{proposition}
\begin{proof}
    Let $p \in \mathcal{U}_{\varphi}.$ There is an orthonormal basis for $\mathfrak{u}(T_pM)$ such that $\mu_{\varphi}= \sum m_i I_{ii}$ at $p \in M$ and thus $H= \sum h_i I_{ii}$ with $h_i=2 - \frac{m_i}{|\varphi|^2}.$ Since $I_{ii} Z_j = \sqrt{-1} \delta_{ij} Z_i$, it follows that $\mu_{\varphi} \in \operatorname{End}(T^{1,0}M)$ satisfies $\mu_{\varphi}(Z_i) = \sqrt{-1} m_i Z_i$ and hence $(- J \circ H)(Z_i)=h_i Z_i$ for $i=1, \ldots, n.$ As in Remark \ref{HolomorphicFormsWeightedDifferentialIdentity} we compute
\begin{align*}
    \tr_{- J \circ H} \nabla^{1,1} |\varphi|^2 = \sum_i h_i \nabla^2_{Z_i, \overline{Z_i}} | \varphi|^2 = \sum_{i} h_i | \nabla_{Z_i} \varphi|^2 + \sqrt{-1} g( \mathcal{R}( H) \cdot \varphi, \bar{\varphi})
\end{align*}
and Proposition \ref{RicciAsTrace} applied to $H = 2 J - \frac{1}{|\varphi|^2} {\mu_{\varphi}}$ proves the expression for the curvature term. 

Ellipticity of $\sum_i h_i \nabla^2_{Z_i, \overline{Z_i}}$ is immediate as $1 \leq h_i \leq 2$ for $i=1, \ldots, n.$
\end{proof}

\begin{corollary}
\label{BochnerForHolomorphicForms}
Let $(M,g)$ be a closed connected K\"ahler manifold of complex dimension $n$ and let $1\leq p \leq n$. 

If the K\"ahler curvature operator $\mathcal{R}$ of $(M,g)$ is $p(2n-p)$-nonnegative, then every holomorphic $(p,0)$-form is parallel and $h^{p,0}(M) \leq \binom{n}{p}.$

If, in addition, $\mathcal{R}$ is $p(2n-p)$-positive at one point, then $h^{p,0}(M)=0$.

On the other hand, if $\mathcal{R}$ is $k$-nonnegative for some $k<p(2n-p)$ and $h^{p,0}(M)>0,$ then $\mathcal{R} \geq 0$ and $s_{p(2n-p)}(\mathcal{R}) \equiv 0.$
\end{corollary}
\begin{proof}
    Let $\varphi$ be a holomorphic $p$-form and suppose that $\varphi$ does not vanish identically. As in Proposition \ref{WeightedBochnerFormulaHolomorphicForms}, consider the operator $H = 2 J - \frac{1}{|\varphi|^2} {\mu_{\varphi}}$ on $\mathcal{U}_{\varphi}= \{ p \in M \ | \ \varphi_p \neq 0 \}.$ 
    
    Corollary \ref{CurvatureEstimateHolomForms} shows that $\tr \left( \mathcal{R} \mathcal{C}_{\varphi} \right) \geq |\varphi|^2 s_{p(2n-p)}(\mathcal{R})  \geq 0$ provided $\mathcal{R}$ is $p(2n-p)$-nonnegative. In this case, Proposition \ref{WeightedBochnerFormulaHolomorphicForms} implies that the operator $\tr_{- J \circ H} \nabla^{1,1}$ is elliptic on $\mathcal{U}_{\varphi}$ and moreover nonnegative on $|\varphi|^2.$ As $M$ is closed and connected, the strong maximum principle implies that $|\varphi|^2$ is constant, see for example \cite[Theorem 3.5]{GilbargTrudingerEllipticPDE}. Hence, we conclude from the weighted Bochner formula in Proposition \ref{WeightedBochnerFormulaHolomorphicForms} that
    \begin{equation*}
        0 \geq \sum_i h_i |\nabla_{Z_i} \varphi|^2 + |\varphi|^2 s_{p(2n-p)}(\mathcal{R}), 
    \end{equation*}
    and as both terms are nonnegative, this implies $\nabla^{1,0}\varphi=0.$ As $\varphi$ is holomorphic, it is parallel and the bound on the Hodge number follows by evaluation of parallel forms at a point. Moreover, if $s_{p(2n-p)}(\mathcal{R})>0$ at one point, then $\varphi=0.$

    If $s_k(\mathcal{R}) \geq 0$ for some $k<p(2n-p)$ and there exists a non-vanishing holomorphic $p$-form, then it is parallel and $s_{p(2n-p)}(\mathcal{R})=0.$ However, if $\lambda_1<0$ and $s_k(\mathcal{R}) \geq 0,$ then $\lambda_{\lceil k \rceil}>0$ and hence $0 \leq s_k(\mathcal{R}) < s_{p(2n-p)}( \mathcal{R}) =0.$ As this is impossible, $\mathcal{R}$ is nonnegative. 
\end{proof}

\begin{remark}
    \label{TorusRigidity}
    \normalfont
    If $1 \leq p <n,$ $s_{p(2n-p)}(\mathcal{R}) \geq 0$ and $h^{p,0}(M)= \binom{n}{p},$ then $M$ is isometric to a complex torus. To see that $M$ is flat, note that the curvature tensor acts trivially on $H^{p,0}(M, \C)$ as every holomorphic $p$-form is parallel. Therefore, if $p \in M$ and $X,Y \in T_pM,$ then $R(X,Y) \in \mathfrak{u}(T_pM)$ acts trivially on $\Lambda^{p,0}T^{*}_pM.$ If $Z_1, \ldots, Z_n$ is a unitary basis for $T^{1,0}_pM$ such that $R(X,Y)Z_i = \sqrt{-1} \lambda_i Z_i,$ then
    \begin{align*}
        R(X,Y) \cdot Z^{i_1} \wedge \ldots \wedge Z^{i_p} = - \sqrt{-1} (\lambda_{i_1} + \ldots + \lambda_{i_p}) Z^{i_1} \wedge \ldots \wedge Z^{i_p} =0
    \end{align*}
    and thus $\lambda_{i_1} + \ldots + \lambda_{i_p}=0.$ As $p<n,$ it follows that $\lambda_1= \ldots = \lambda_n = 0$ and $M$ is flat. One may now check that every deck-transformation is a translation and $M$ is isometric to a complex torus.
    
    On the other hand, if $M$ has nonnegative scalar curvature, $s_{n^2}(\mathcal{R}) \geq 0,$ and $h^{n,0}(M)=1$, then $M$ is Ricci flat and $K3$ surfaces provide non-flat examples. 
\end{remark}

\section{Applications to $(n-1,1)$-forms}
\label{SectionN11Forms}

We now specialize to primitive $(n-1,1)$-forms. According to \cite[Lemma 3.1]{WinkVanishingN11}, given a primitive $\varphi \in \Lambda^{n-1,1}V^*$ we may choose a unitary basis $Z_1, \ldots, Z_n$ for $V^{1,0}$ with dual coframe
$Z^1, \ldots, Z^n$ in which 
\begin{align*}
    \varphi=\zeta\sum_{k=1}^n a_k\theta_k,
\qquad
a_k\geq0,
\qquad
|\zeta|=1,
\end{align*}
where
\begin{align*}
    \Omega=Z^1\wedge \ldots \wedge Z^n,
\qquad
\theta_k=\iota_{Z_k} \Omega \wedge \overline{Z^k}.
\end{align*}
Since the forms $\theta_k$ are orthonormal, we have 
\begin{align*}
    |\varphi|^2=\sum_{k=1}^n a_k^2.
\end{align*}

\begin{proposition}
\label{JordanMomentBasisLieAlgebra}
    For $\varphi = \zeta \sum_{k=1}^n a_k  \theta_k$ we have 
\begin{align*}
\mathcal{J}_{\mu_\varphi}(R_{ij})
&=(|\varphi|^2-(a_i^2+a_j^2))R_{ij}, && i <j, \\
\mathcal{J}_{\mu_\varphi}(I_{ij})
&=(|\varphi|^2-(a_i^2+a_j^2))I_{ij},
&& i<j, \\
\mathcal{J}_{\mu_\varphi}(I_{ii})
&=(|\varphi|^2-2a_i^2)I_{ii}. && 
\end{align*}
\end{proposition}

\begin{proof}
    Note that by definition $\mu_{e^{it} \varphi} = \mu_{\varphi}.$ Thus, we may consider $\varphi_0 = \bar{\zeta} \varphi.$ Recall from the proof of \cite[Proposition 3.2]{WinkVanishingN11} that
\begin{align*}
    R_{ij} \varphi_0 
    & = \frac{a_i-a_j}{\sqrt{2}} \left( \iota_{Z_i} \Omega \wedge \overline{Z^j} +  \iota_{Z_j} \Omega \wedge \overline{Z^i} \right), \\
    I_{ij} \varphi_0 & = \sqrt{-1}  \ \frac{a_i+a_j}{\sqrt{2}} \left( \iota_{Z_i} \Omega \wedge \overline{Z^j} +  \iota_{Z_j} \Omega \wedge \overline{Z^i} \right), \\
    I_{ii} \varphi_0
    & = - \sqrt{-1} \ \left( \varphi_0 - 2 a_i \iota_{Z_i} \Omega \wedge \overline{Z^i} \right) = - \sqrt{-1} ( \varphi_0 -2 a_i \theta_i).
\end{align*}
It follows that for $i <j$ we have
\begin{align*}
    g(R_{ij}, \mu_{\varphi_0}) & = 0, \\
    g(I_{ij}, \mu_{\varphi_0}) & = 0,\\
    g(I_{ii}, \mu_{\varphi_0}) & =|\varphi_0|^2 -2 a_i g(\theta_i, \overline{\varphi_0})=|\varphi|^2 -2 a_i^2.
\end{align*}
The definition of $\mu_{\varphi_0}$ now yields
\begin{align*}
    \mu_{\varphi_0}=\sum_i(|\varphi|^2-2a_i^2)I_{ii}.
\end{align*}
Thus, we can use \eqref{JordanMomentInBasis} with $m_i=|\varphi|^2-2a_i^2$ to prove the proposition since 
\begin{align*}
    \frac{m_i+m_j}{2} = \frac{(|\varphi|^2-2a_i^2)+(|\varphi|^2-2a_j^2)}{2}=|\varphi|^2-a_i^2-a_j^2.
\end{align*}
\end{proof}

\begin{corollary}
\label{AdjustedOperatorInBasis}
    Let $\varphi = \zeta \sum_{k=1}^n a_k  \theta_k.$ If $\eta^{ij}=e^i \wedge f^i \wedge e^j \wedge f^j$ and $\eta = \sum_{i<j} c_{ij} \eta^{ij},$ then
    \begin{align*}
        ( \mathcal{B}_{\varphi, \sigma} + \hat{\eta} )(R_{ij}) = & \left( (1- \sigma)|\varphi|^2 + \sigma (a_i^2 +a_j^2)-2a_i a_j-c_{ij} \right) R_{ij} , && i < j, \\
        ( \mathcal{B}_{\varphi, \sigma}  + \hat{\eta} )(I_{ij}) = & \left( (1- \sigma)|\varphi|^2 + \sigma (a_i^2 +a_j^2)+2a_i a_j-c_{ij} \right) I_{ij}, && i < j, \\
        ( \mathcal{B}_{\varphi, \sigma}  + \hat{\eta} )(I_{ii}) = & \left((2-\sigma)|\varphi|^2 -2 (1 - \sigma)a_i^2 \right) I_{ii} && \\ 
        & \ + \sum_{j \neq i} \left( |\varphi|^2 - 2 (a_i^2+a_j^2) + c_{ij} \right) I_{jj}, &&
    \end{align*}
    where we use the convention $c_{ji}=c_{ij}.$ Moreover, we have
        \begin{align*}
        \tr ( \mathcal{B}_{\varphi, \sigma} + \hat{\eta} ) = \left( (n-1)(n+2) - \sigma n (n-2) \right) |\varphi|^2 - 2 \sum_{i<j} c_{ij}.
    \end{align*}
\end{corollary}
\begin{proof}
Set $\varphi_0 = \bar{\zeta} \varphi$ as before. Note that \cite[Proposition 3.2]{WinkVanishingN11} shows that 
\begin{align*}
    \mathcal{A}_{\varphi_0}(R_{ij}) & = (a_i - a_j)^2 R_{ij}, && i < j, \\
    \mathcal{A}_{\varphi_0}(I_{ij}) & = (a_i + a_j)^2 I_{ij}, && i < j, \\
    \mathcal{A}_{\varphi_0}(I_{ii}) & = | \varphi_{0} |^2 I_{ii} + \sum_{j \neq i} \left( | \varphi_0|^2 -2( a_i^2 +a_j^2) \right) I_{jj} &&
\end{align*}
and in the proof of \cite[Theorem 3.3]{WinkVanishingN11} it is established that 
 \begin{align*}
        \widehat{\eta^{ij}}(R_{kl}) & = - \delta_{ik}\delta_{jl}  R_{ij}, && i<j, \ k<l, \\
        \widehat{\eta^{ij}}(I_{kl}) & = - \delta_{ik}\delta_{jl}  I_{ij}, && i<j, \ k<l,  \\
        \widehat{\eta^{ij}}(I_{kk}) & = \delta_{ik} I_{jj} + \delta_{jk} I_{ii}, && i<j.
    \end{align*}
    Adding up the terms yields the formulas for $\mathcal{B}_{\varphi, \sigma} + \hat{\eta}= \mathcal{A}_{\varphi} + (1- \sigma) \mathcal{J}_{\mu_{\varphi}} + \hat{\eta}.$

    For the traces the above identities show
\begin{align*}
    \tr(\mathcal{A}_{\varphi})
    &= n|\varphi|^2
    + \sum_{i<j}
    \left((a_i-a_j)^2+(a_i+a_j)^2\right) \\
    &= n|\varphi|^2
    + 2(n-1)\sum_i a_i^2
    = (3n-2)|\varphi|^2,
    \\
    \tr(\hat{\eta})
    &= -2\sum_{i<j}c_{ij}.
\end{align*}
Remark \ref{TraceJMu} and the computation in the
proof of Proposition \ref{JordanMomentBasisLieAlgebra} give
\begin{align*}
    \tr(\mathcal{J}_{\mu_{\varphi}})
    = n g(J,\mu_{\varphi})
    = n\sum_i\left(|\varphi|^2-2a_i^2\right)
    = n(n-2)|\varphi|^2.
\end{align*}
Since
$\mathcal{B}_{\varphi,\sigma}
=\mathcal{A}_{\varphi}
+(1-\sigma)\mathcal{J}_{\mu_{\varphi}}$,
adding these formulas yields the claim.
\end{proof}

In view of Theorem \ref{DualityTheorem}, for a primitive $(n-1,1)$-form $\varphi,$ we now construct a concrete adjustment $\eta \in \Lambda^{2,2}_{\R}V^*$ for the operator $\mathcal{B}_{\varphi, \sigma}.$

\begin{theorem}
\label{ChoiceOfCorrectionOperator}
    Let $\sigma \in [0,1]$ and $\varphi = \zeta \sum_{k=1}^n a_k  \theta_k \in \Lambda^{n-1,1}V^*$ be non-zero. Then there exists $\eta \in \Lambda^{2,2}_{\R} V^*$ such that 
    \begin{align*}
        0 \leq \mathcal{B}_{\varphi, \sigma} + \hat{\eta} \leq \left( (2-\sigma)|\varphi|^2 +\frac{2\sigma}{|\varphi|^2} \sum_{i<j} a_i a_j (a_i^2+a_j^2)  \right) \id_{\Lambda^{1,1}_{\R}V} 
    \end{align*}
    and 
        \begin{align*}
            \tr (\mathcal{B}_{\varphi, \sigma} + \hat{\eta} ) = & \ ( 2(n-1)^2 - \sigma n (n-2) ) |\varphi|^2 + 4 \sum_{i<j} a_i a_j \\ 
            & \ - \frac{4 \sigma}{|\varphi|^2} \sum_{i < j} a_i a_j \left( | \varphi|^2  - ( a_i^2 + a_j^2) \right).
        \end{align*}
\end{theorem}
\begin{proof}
    If $|\varphi|^2>0,$ choosing 
    \begin{align*}
        c_{ij}= - |\varphi|^2 + 2(a_i^2 + a_j^2) -2 a_i a_j+2 \sigma \frac{a_i a_j}{|\varphi|^2}(|\varphi|^2-(a_i^2+a_j^2))
    \end{align*}
    yields
    \begin{align*}
        \left( \mathcal{B}_{\varphi, \sigma} + \hat{\eta} \right) (R_{ij})  = & \  \left( 2-\sigma- 2 \sigma \frac{a_i a_j}{|\varphi|^2}\right) \left( |\varphi|^2-(a_i^2 +a_j^2) \right)  R_{ij}, \\
        \left( \mathcal{B}_{\varphi, \sigma} + \hat{\eta} \right)(I_{ij})  = & \ \left( \left( 2-\sigma- 2 \sigma \frac{a_i a_j}{|\varphi|^2}\right) \left( |\varphi|^2-(a_i^2 +a_j^2) \right) + 4 a_i a_j \right) I_{ij}, \\
        \left( \mathcal{B}_{\varphi, \sigma} + \hat{\eta} \right)(I_{ii}) = & \ \left( (2-\sigma) |\varphi|^2 - 2(1 - \sigma) a_i^2 \right) I_{ii} \\
        & \ -2 \sum_{j \neq i} a_i a_j \left( 1 - \sigma + \frac{\sigma}{|\varphi|^2}(a_i^2 +a_j^2) \right) I_{jj}.
    \end{align*}
    
    (a) To prove that $\mathcal{B}_{\varphi, \sigma} + \hat{\eta}$ is nonnegative, note that $a_i a_j \leq \frac{1}{2}(a_i^2 + a_j^2) \leq \frac{1}{2} |\varphi|^2$ shows that the eigenvalues corresponding to $R_{ij}$ and $I_{ij}$ are nonnegative.  

    If $X= \sum_i x_i I_{ii},$ then 
    \begin{align*}
        g((& \mathcal{B}_{\varphi, \sigma}  +  \hat{\eta} )(X),X) = \\
        = & \  \sum_{i=1}^n \left( (2-\sigma) |\varphi|^2 -2 (1 - \sigma) a_i^2 \right) x_i^2 - 4 \sum_{i < j} a_i a_j ( 1 - \sigma + \frac{\sigma}{|\varphi|^2} (a_i^2 + a_j^2) ) x_i x_j \\
        = & \ (2 -\sigma) | \varphi|^2 |X|^2 - 2 (1 - \sigma)  \left( \sum_{i=1}^n a_i^2 x_i^2 + \sum_{i \neq j} a_i a_j x_i x_j \right) - \frac{4 \sigma}{|\varphi|^2} \sum_{i \neq j} a_i^3 a_j x_i x_j \\
        = & \ (2 -\sigma) | \varphi|^2 |X|^2 - 2 (1 - \sigma) \left( \sum_{i=1}^n a_i x_i \right)^2 
        \\
        & \ 
        - \frac{4 \sigma}{|\varphi|^2} \sum_{i=1}^n a_i^3 x_i \left(-a_i x_i +  \sum_{j=1}^n a_j x_j \right) \\
        = & \ (2 -\sigma) | \varphi|^2 |X|^2 - 2 (1 - \sigma) \left( \sum_{i=1}^n a_i x_i \right)^2 \\
        & \ + \frac{\sigma}{|\varphi|^2} \sum_{i=1}^n a_i^2 \left( 2 a_i x_i - \sum_{j=1}^n a_j x_j \right)^2 - \frac{\sigma}{|\varphi|^2} \left( \sum_{i=1}^n a_i^2 \right)\left( \sum_{j=1}^n a_j x_j \right)^2 \\
        = & \ (2 -\sigma) \left( | \varphi|^2 |X|^2 -   \left( \sum_{i=1}^n a_i x_i \right)^2 \right)  + \frac{\sigma}{|\varphi|^2} \sum_{i=1}^n a_i^2 \left( 2a_i x_i - \sum_{j=1}^n a_j x_j \right)^2 
        \geq  0
    \end{align*}
    by Cauchy-Schwarz. 

    (b) For $\sigma \in [0,1]$ the eigenvalues corresponding to $R_{ij}$ and $I_{ij}$ are bounded by
    \begin{align*}
    \left( 2-\sigma- 2 \sigma \frac{a_i a_j}{|\varphi|^2}\right) & \left( |\varphi|^2-(a_i^2 +a_j^2) \right) + 4 a_i a_j = \\ 
    = & \ (2-\sigma) \left( |\varphi|^2 - (a_i-a_j)^2 \right)
            +\frac{2\sigma}{|\varphi|^2} a_i a_j(a_i^2+a_j^2)\\
    \leq  & \ (2-\sigma)|\varphi|^2
            +\frac{2\sigma}{|\varphi|^2} \sum_{k<l} a_k a_l (a_k^2+a_l^2).
    \end{align*}
    Furthermore, if as above $X= \sum_i x_i I_{ii},$ then 
    \begin{align*}
        g((\mathcal{B}_{\varphi, \sigma}+ \hat{\eta})(X),X) = & \  \sum_{i=1}^n \left( (2-\sigma) |\varphi|^2 -2 (1 - \sigma) a_i^2 \right) x_i^2 \\
        & - 4 \sum_{i < j} a_i a_j ( 1 - \sigma + \frac{\sigma}{|\varphi|^2} (a_i^2 + a_j^2) ) x_i x_j \\
        = & \ (2-\sigma) |\varphi|^2 |X|^2 - 2 (1 - \sigma ) \sum_{i,j} a_i a_j x_i x_j \\
        & \ - \frac{4 \sigma}{|\varphi|^2} \sum_{i < j} a_i a_j (a_i^2 + a_j^2) x_i x_j \\
        \leq & \ (2-\sigma) |\varphi|^2 |X|^2 - 2( 1- \sigma) \left( \sum_i a_i x_i \right)^2  \\
        & \ + \frac{2 \sigma}{|\varphi|^2} |X|^2 \sum_{i < j } a_i a_j(a_i^2+a_j^2)   \\
        \leq & \ (2-\sigma) |\varphi|^2 |X|^2 + \frac{2 \sigma}{|\varphi|^2} |X|^2 \sum_{i < j } a_i a_j (a_i^2 + a_j^2 )
        \end{align*}
        since $-x_i x_j \leq \frac{1}{2}(x_i^2 + x_j^2) \leq \frac{1}{2}|X|^2$ and $a_i^2 + a_j^2 \leq |\varphi|^2$ if $i<j.$

        Note that
        \begin{align*}
            \sum_{i < j} c_{ij} = & \ \left( 2(n-1) - \binom{n}{2} \right) | \varphi|^2 - 2 \sum_{i < j} a_i a_j \\
            & \ + \frac{2 \sigma}{|\varphi|^2 } \sum_{i <j} a_i a_j \left( | \varphi |^2 - (a_i^2 +a_j^2) \right) 
        \end{align*}
        and thus the formula for the trace in Corollary \ref{AdjustedOperatorInBasis} yields
        \begin{align*}
            \tr (\mathcal{B}_{\varphi, \sigma} + \hat{\eta} ) = & \ ( 2(n-1)^2 - \sigma n (n-2) ) |\varphi|^2 + 4  \sum_{i<j} a_i a_j \\ 
            & \ - \frac{4 \sigma}{|\varphi|^2} \sum_{i < j} a_i a_j \left( | \varphi|^2  - ( a_i^2 + a_j^2) \right).
        \end{align*}
\end{proof}

\begin{corollary}
\label{ChoiceOfSigmaAndEpsilon}
    Let $n \geq 3.$ Set 
    \begin{align*}
        \varepsilon=\frac{1}{(n-1)^2} \ \text{ and } \ \sigma=\frac{2}{(n-1)^2+\varepsilon}.
    \end{align*}
    For every primitive $0 \neq \varphi \in \Lambda^{n-1,1}V^*$ there exists $\eta \in \Lambda^{2,2}_{\R}V^*$ such that 
    \begin{align*}
        0 \leq \mathcal{B}_{\varphi, \sigma} + \hat{\eta} < \frac{\tr(\mathcal{B}_{\varphi, \sigma} + \hat{\eta})}{(n-1)^2+ \varepsilon} \id_{\Lambda^{1,1}_{\R}V}.
    \end{align*}
\end{corollary}
\begin{proof}
    From the discussion at the beginning of this section we may assume that $\varphi= \zeta \sum_{k=1}^n a_k  \theta_k$. Hence, we deduce from Theorem \ref{ChoiceOfCorrectionOperator} that
    \begin{align*}
        \tr(\mathcal{B}_{\varphi, \sigma} + \hat{\eta}) \geq  \left( (2- \sigma ) (n-1)^2 + \sigma \right) | \varphi|^2 + \frac{4}{|\varphi|^2} \sum_{i<j} a_i a_j (a_i^2+a_j^2).
    \end{align*}    
    With the explicit choices of $\varepsilon$ and $\sigma$ we obtain
    \begin{align*}
        \tr(\mathcal{B}_{\varphi, \sigma} + \hat{\eta}) \geq 
        & \ \left( (n-1)^2 + \varepsilon \right) \left( (2-\sigma) | \varphi|^2 + \frac{2 \sigma}{|\varphi|^2} \sum_{i<j} a_i a_j (a_i^2 +a_j^2) \right) \\
        & \ + \sigma \varepsilon (1- \varepsilon) |\varphi|^2 
    \end{align*}
    and thus
    \begin{align*}
        0 & \leq \mathcal{B}_{\varphi, \sigma} + \hat{\eta} \leq 
        \left( (2-\sigma)|\varphi|^2 + \frac{2\sigma}{|\varphi|^2} \sum_{i<j} a_i a_j (a_i^2+a_j^2) \right) \id_{\Lambda^{1,1}_{\R}V} \\
        & < \frac{\tr( \mathcal{B}_{\varphi, \sigma} + \hat{\eta})}{(n-1)^2+ \varepsilon} \id_{\Lambda^{1,1}_{\R}V}.
    \end{align*}
\end{proof}

\begin{corollary}
\label{PrimitiveN11Forms}
Let $n \geq 3$ and $k=(n-1)^2+\frac{1}{(n-1)^2}.$ If $(M,g)$ is a closed connected K\"ahler manifold of complex dimension $n$ with $k$-nonnegative K\"ahler curvature operator, then every primitive harmonic $(n-1,1)$-form is parallel.

If, in addition, $\mathcal{R}$ is $k$-positive at one point, then every primitive harmonic $(n-1,1)$-form vanishes.

On the other hand, if there exists a non-zero primitive harmonic $(n-1,1)$-form, then $\mathcal{R} \geq 0$ and $s_{\lceil k \rceil}(\mathcal{R}) \equiv 0.$
\end{corollary}
\begin{proof}
    Let $\varepsilon = \frac{1}{(n-1)^2}$ and pick $\sigma=\frac{2}{(n-1)^2+\varepsilon}$ as in Corollary \ref{ChoiceOfSigmaAndEpsilon}. Let $\varphi$ be a primitive harmonic $(n-1,1)$-form. Lemma \ref{LemmaBochnerFormulas} proves that 
\begin{align*}
    0= & \ (2-\sigma)\|\nabla^{1,0}\varphi\|_{L^2}^2 +\sigma\|\nabla^{0,1}\varphi\|_{L^2}^2
 \\
 & \  +\int_M g\left(\Ric_L(\varphi)+\sqrt{-1}(1-\sigma)(\mathcal{R}(J))\varphi, \bar{\varphi} \right) dV_g.
\end{align*}
Corollary \ref{CurvatureTermFamilyBochner} says that we may write the curvature term as
\begin{align*}
    g\left(\Ric_L(\varphi)+\sqrt{-1}(1-\sigma)(\mathcal{R}(J))\varphi, \bar{\varphi} \right) = \tr( \mathcal{R} \mathcal{B}_{\varphi, \sigma}),
\end{align*}
where $\mathcal{B}_{\varphi, \sigma}$ is defined in Definition \ref{DefinitionOperators}. Corollary \ref{ChoiceOfSigmaAndEpsilon} yields a continuous real $(2,2)$-form $\eta$ such that 
    \begin{align*}
        0 \leq \mathcal{B}_{\varphi, \sigma} + \hat{\eta} \leq \frac{\tr( \mathcal{B}_{\varphi, \sigma} + \hat{\eta})}{(n-1)^2+ \varepsilon} \id_{\Lambda^{1,1}_{\R}TM}
    \end{align*}
    and the second inequality is strict whenever $\varphi_p \neq 0$ at $p \in M.$
    
    Theorem \ref{DualityTheorem} shows that 
    \begin{align*}
        g\left(\Ric_L(\varphi)+\sqrt{-1}(1-\sigma)(\mathcal{R}(J))\varphi, \bar{\varphi} \right) & = \tr( \mathcal{R} \mathcal{B}_{\varphi, \sigma} ) \\
        & \geq  \frac{\tr( \mathcal{B}_{\varphi, \sigma} + \hat{\eta})}{(n-1)^2+ \varepsilon} s_{(n-1)^2+\varepsilon}(\mathcal{R}).\end{align*}
    
    Consequently, if the K\"ahler curvature operator is $((n-1)^2+\varepsilon)$-nonnegative, then the curvature term in the Bochner formula is nonnegative. As $\sigma \in (0,1),$ it follows that every primitive harmonic $(n-1,1)$-form $\varphi$ is parallel. 
    
    Notice that the curvature term vanishes on a parallel form. This implies that every primitive harmonic $(n-1,1)$-form $\varphi$ satisfies $\tr( \mathcal{R} \mathcal{B}_{\varphi, \sigma})=0.$ If, in addition, the K\"ahler curvature operator is $((n-1)^2+\varepsilon)$-positive at $p \in M,$ then Theorem \ref{DualityTheorem} shows that $\mathcal{B}_{\varphi, \sigma} +\hat{\eta} = 0$ at $p \in M.$ The formula for $\tr(\mathcal{B}_{\varphi, \sigma} +\hat{\eta})$ in Theorem \ref{ChoiceOfCorrectionOperator} implies that  $\varphi$ vanishes at $p$ and, as it is parallel, $\varphi \equiv 0.$ 
    
    On the other hand, if there is a non-vanishing primitive harmonic $(n-1,1)$-form $\varphi,$ then it is parallel and hence $\eta \in \Lambda^{2,2}_{\R}T^*M$ is parallel also. Moreover,
    \begin{align*}
        0 \geq ((n-1)^2+\varepsilon) \int_M \tr( \mathcal{R} \mathcal{B}_{\varphi, \sigma}) dV_g \geq \int_M \tr( \mathcal{B}_{\varphi, \sigma} + \hat{\eta} ) s_{(n-1)^2+\varepsilon}(\mathcal{R}) dV_g \geq 0 
    \end{align*}
    implies that $\tr( \mathcal{R} \mathcal{B}_{\varphi, \sigma}) \equiv 0$ and $s_{(n-1)^2+\varepsilon}(\mathcal{R}) \equiv 0$ since $\tr( \mathcal{B}_{\varphi, \sigma} + \hat{\eta})>0$ everywhere. Remark \ref{NonnegativityWithStrictTraceImprovement} and the strict inequality in Corollary \ref{ChoiceOfSigmaAndEpsilon} imply that $\mathcal{R}$ is nonnegative. Thus, $\lambda_1 = \ldots = \lambda_{(n-1)^2+1}=0.$
\end{proof}

\textit{Proof of Theorem \ref{MainTheoremN11Forms}.} By the Hard Lefschetz Theorem \cite[Proposition 3.3.13]{HuybrechtsComplexGeometry} and Hodge theory, the $(n-1,1)$-Dolbeault cohomology decomposes into primitive harmonic $(n-1,1)$-forms and harmonic $(n-2,0)$-forms (wedged with the K\"ahler form). 

If the K\"ahler curvature operator is $(n^2-4)$-nonnegative, then Corollary \ref{BochnerForHolomorphicForms} implies that every harmonic $(n-2,0)$-form is parallel. In particular, with $\varepsilon=\frac{1}{(n-1)^2},$ Corollary \ref{PrimitiveN11Forms} implies that every harmonic $(n-1,1)$-form is parallel provided the K\"ahler curvature operator is $((n-1)^2+\varepsilon)$-nonnegative. Evaluation of parallel forms at a point $p \in M$ implies that $h^{n-1,1}(M) \leq \dim_{\C} \Lambda^{n-1,1}T_pM = n^2.$

The same argument proves that every harmonic $(n-1,1)$-form vanishes provided the K\"ahler curvature operator is $((n-1)^2+\varepsilon)$-positive.

On the other hand, suppose that $\mathcal{R}$ is $((n-1)^2+\varepsilon)$-nonnegative and there is a non-vanishing harmonic $(n-1,1)$-form. Then either its primitive part does not vanish or $h^{n-2,0}(M)>0.$ In either case, Corollary \ref{PrimitiveN11Forms} or Corollary \ref{BochnerForHolomorphicForms} proves that $\mathcal{R}$ is nonnegative and $s_{(n-1)^2+1}(\mathcal{R}) \equiv 0.$ $\hfill \Box$

\begin{example}
    \label{ExampleAlgebraicRestrictions}
    \normalfont
Let $n \geq 5$ and let 
    \begin{align*}
        \mathcal{R}_{\mathbb{CP}^n} = 2 \id_\mathfrak{u}(V) + 2 J \otimes J^*
    \end{align*}
    denote the algebraic K\"ahler curvature operator corresponding to $\mathbb{CP}^n$ with the Fubini-Study metric and sectional curvatures in the interval $[1,4].$ Recall that
    \begin{align*}
        \mathcal{R}_{\mathbb{CP}^n}(J) = 2(n+1) J \ \text{ and } \
        \left(\mathcal{R}_{\mathbb{CP}^n}\right)_{|J^{\perp}}  = 2 \id_{J^{\perp}}.
    \end{align*}

    It is straightforward to check that the operator 
    \begin{align*}
        \mathcal{R}_B=2 R_{12} \otimes R_{12}^* - I_{12} \otimes I_{12}^* - \frac{1}{2}  \left(I_{11}-I_{22}\right) \otimes \left(I_{11}-I_{22}\right)^*
    \end{align*}
    defines an algebraic Bochner operator, that is, a Ricci-flat K\"ahler curvature operator. In particular, $\mathcal{R}_B(J)=0.$ The algebraic K\"ahler curvature operator 
    \begin{align*}
        \mathcal{R}_c = \frac{c}{2} \mathcal{R}_{\mathbb{CP}^n} + \mathcal{R}_B
    \end{align*}
    satisfies $s_{n^2-4}(\mathcal{R}_c)=(n^2-4)c-2$ for every $c>0.$ 

    If $\frac{2}{n^2-4}< c<\frac{2}{n(n-1)},$ then the primitive $(n-1,1)$-form 
    \begin{align*}
        \psi = \frac{1}{\sqrt{2}} \left( Z^1 \wedge \overline{Z^2} - Z^2 \wedge \overline{Z^1} \right) \wedge Z^3 \wedge \ldots \wedge Z^n
    \end{align*}
    satisfies 
    \begin{align}
        \tr( \mathcal{R}_{c} \mathcal{B}_{\psi, \sigma} ) & = c \tr( \mathcal{B}_{\psi, \sigma}) + c g( \mathcal{B}_{\psi, \sigma}(J), J) + \tr(\mathcal{R}_B \mathcal{B}_{\psi, \sigma} ) \notag \\
        & =  - 4 + 2n(n-1)c - (n+1)(n-2) \sigma c < 0 \label{CurvatureTermOfExample}
    \end{align}
    for all $\sigma \geq 0$ while $s_{n^2-4}(\mathcal{R}_c)>0.$
    
    To prove \eqref{CurvatureTermOfExample}, note that in terms of the normal form description in section \ref{SectionN11Forms} we have $\psi = \frac{(-1)^{n-1}}{\sqrt{2}} \left( \theta_1 + \theta_2 \right)$ and it follows from Corollary \ref{AdjustedOperatorInBasis} that  
    \begin{align*}
        \tr( \mathcal{B}_{\psi, \sigma}) = (n-1)(n+2) - \sigma n (n-2).
    \end{align*}
    To compute the second term, note that $J \psi = -\sqrt{-1}(n-2)\psi,$ and together with Proposition \ref{JordanMomentBasisLieAlgebra} we obtain 
    \begin{align*}
        g( \mathcal{B}_{\psi, \sigma}(J), J) & = |J \psi|^2 + (1-\sigma) g( \mathcal{J}_{\mu_{\psi}}(J), J) \\
        & = (n-2)^2 + (1-\sigma)(n-2) = (n-2)(n-1-\sigma).
    \end{align*}
    Finally, 
    \begin{align*}
        \tr(\mathcal{R}_B \mathcal{B}_{\psi, \sigma} ) & = \tr(\mathcal{R}_B  \mathcal{A}_{\psi} ) \\
        & = 2 |R_{12} \psi|^2 - |I_{12} \psi|^2 - \frac{1}{2} | \left( I_{11} - I_{22} \right) \psi |^2 \\
        & = 0 -2 -2 =-4.
    \end{align*}
\end{example}


\end{document}